\documentclass[11pt]{amsart}

\usepackage[margin=1.4in]{geometry}

\usepackage{amsmath,amssymb,amsthm}

\usepackage{hyperref}

\usepackage{xcolor}

\theoremstyle{plain}
\newtheorem{theorem}{Theorem}[section]
\newtheorem{lemma}[theorem]{Lemma}
\newtheorem{proposition}[theorem]{Proposition}
\newtheorem{corollary}[theorem]{Corollary}

\theoremstyle{definition}

\newtheorem{example}[theorem]{Example}

\theoremstyle{remark}
\newtheorem{remark}[theorem]{Remark}

\newcommand{\R}{\mathbb{R}}

\newcommand{\Ecal}{\mathcal{E}}
\newcommand{\Hcal}{\mathcal{H}}
\newcommand{\Mcal}{\mathcal{M}}
\newcommand{\Pcal}{\mathcal{P}}
\newcommand{\Ucal}{\mathcal{U}}

\DeclareMathOperator{\id}{id}
\DeclareMathOperator{\supp}{supp}
\DeclareMathOperator{\Vol}{Vol}
\newcommand{\onabla}{\overline{\nabla}}

\numberwithin{equation}{section}

\title[Bounded ancient caloric functions and ends of translators]{Sharp estimates for bounded ancient caloric functions and ends of translating solitons}
\author[K. Kunikawa]{Keita Kunikawa}
\address{Department of Mathematical Sciences, Tokushima University, 2-1 Minamijyousanjima-cho, Tokushima 770-8506, Japan}
\email{kunikawa@tokushima-u.ac.jp}
\date{}

\begin{document}

\begin{abstract}
We establish a sharp dimension estimate in terms of entropy for the space of bounded ancient caloric functions on an ancient mean curvature flow that is proper in spacetime. As a geometric application, we show that the number of ends of a complete translating soliton of dimension at least two is bounded above by its entropy, and that this bound is also sharp.
\end{abstract}

\maketitle

%==============================================================================
\section{Introduction}
%==============================================================================

%------------------------------------------------------------------------------
\subsection{Dimension estimates for spaces of ancient caloric functions}

Let $\Mcal=\{F_t:\Sigma^n\to\R^m\}_{t<0}$ be an \emph{ancient mean curvature flow}, that is, a smooth family of immersions $F_t$ satisfying
\begin{align*}
  \frac{\partial F_t}{\partial t}=H_t
\end{align*}
for all $t<0$, where $H_t$ denotes the mean curvature vector of $F_t$. Here and throughout this article, all manifolds are assumed to be smooth, connected and without boundary unless otherwise stated. A smooth function $U:\Sigma\times(-\infty,0)\to\R$ is called an \emph{ancient caloric function} on $\Mcal$ if
\begin{align*}
  (\partial_t-\Delta_{g_t})U=0,
\end{align*}
where $g_t$ is the metric on $\Sigma$ induced by $F_t$. For $d\geq0$, we denote by $\Pcal_d(\Mcal)$ the space of ancient caloric functions $U$ on $\Mcal$ with polynomial growth of order at most $d$, namely, those satisfying
\begin{align*}
  |U(p,t)|\leq C_U(1+|F_t(p)|^d+|t|^{d/2})
\end{align*}
for some constant $C_U>0$ and for all $(p,t)\in\Sigma\times(-\infty,0)$. In particular, $\Pcal_0(\Mcal)$ is the space of bounded ancient caloric functions and contains all constant functions, so that $\dim\Pcal_0(\Mcal)\geq1$. Moreover, $\Pcal_d(\Mcal)$ is increasing with respect to $d$, and hence
\begin{align*}
  \dim\Pcal_0(\Mcal)\leq\dim\Pcal_d(\Mcal)\leq\dim\Pcal_{d'}(\Mcal)
\end{align*}
for $0\leq d\leq d'$.

In \cite{ColdingMinicozzi12}, Colding and Minicozzi introduced the \emph{entropy} of an immersed submanifold $X:\Sigma^n\to\R^m$, defined by
\begin{align*}
  \lambda(X):=\sup_{x_0\in\R^m,\,t_0>0}
  (4\pi t_0)^{-n/2}\int_\Sigma e^{-\frac{|X-x_0|^2}{4t_0}}\,d\mu.
\end{align*}
Here $d\mu$ denotes the volume element of the metric induced by $X$. The entropy is invariant under reparametrizations, Euclidean isometries and dilations. 

An ancient mean curvature flow $\Mcal$ is said to be \emph{proper in spacetime} if the map $\widehat{F}:\Sigma\times(-\infty,0)\to\R^m\times(-\infty,0)$ defined by
\begin{align*}
  \widehat{F}(p,t):=(F_t(p),t)
\end{align*}
is proper. Note that properness in spacetime implies the properness of each immersion $F_t$ and hence the completeness of $(\Sigma,g_t)$ for every $t<0$. We use properness in spacetime to justify the application of Huisken's monotonicity formula \cite{Huisken90,Ecker04} by means of compactly supported cutoff functions.

In our setting, the dimension estimate of Colding and Minicozzi for $\Pcal_d(\Mcal)$ in terms of entropy can be stated as follows.

\begin{theorem}[{\cite[Theorem 0.5]{ColdingMinicozzi20}}]\label{thm:cm20-dimension}
  There exists a constant $C_n>0$ depending only on $n$ such that if $\Mcal=\{F_t:\Sigma^n\to\R^m\}_{t<0}$ is an ancient mean curvature flow that is proper in spacetime and satisfies
  \begin{align*}
    \lambda(F_t)\leq\lambda_0<\infty
  \end{align*}
  for all $t<0$, then, for any $d\geq1$, 
  \begin{align}\label{eq:cm20-dimension}
    \dim\Pcal_d(\Mcal)\leq C_n\lambda_0d^n. 
  \end{align}
\end{theorem}

The exponent $n$ in \eqref{eq:cm20-dimension} is optimal, as can be seen from the space of caloric polynomials on $\R^n$. For comparison, on fixed complete Riemannian manifolds with nonnegative Ricci curvature, Lin and Zhang \cite{LinZhang19} obtained a dimension bound of order $d^{n+1}$, which was sharpened to order $d^n$ by Colding and Minicozzi \cite{ColdingMinicozzi21}.

%------------------------------------------------------------------------------
\subsection{Rough estimate for the number of ends of translators}\label{subsec:rough-ends}

Let $X:\Sigma^n\to\R^m$ be a complete \emph{translating soliton} (\emph{translator} for short) of the mean curvature flow, namely, an immersion satisfying
\begin{align*}
  H=V^\perp
\end{align*}
for some constant unit vector $V\in\R^m$, where $V^\top$ and $V^\perp$ denote the tangential and normal components of $V$ along $X$, respectively. We identify $V^\top$ with a vector field on $\Sigma$ via $dX$. We adopt this convention for any tangent vector throughout the article. Let $\{\phi_t\}_{t\in\R}$ be the one-parameter group of diffeomorphisms of $\Sigma$ generated by $-V^\top$. Since $\Sigma$ is complete and $|V^\top|\leq1$, the flow $\phi_t$ is defined for all $t\in\R$. Then 
\begin{align*}
  F_t=X\circ\phi_t+tV
\end{align*}
satisfies the mean curvature flow equation, and hence defines an ancient translating mean curvature flow $\Mcal=\{F_t\}_{t<0}$. Since $F_t$ differs from $X$ only by a reparametrization and a translation, we have
\begin{align*}
  \lambda(F_t)=\lambda(X)
\end{align*}
for all $t<0$.

Set $f=-\langle X,V\rangle$ and regard the translator $\Sigma$ as a weighted Riemannian manifold with $d\mu_f=e^{-f}d\mu$. The associated drift Laplacian is given by
\begin{align*}
  \Delta_f=\Delta-\langle\nabla f,\nabla\cdot\rangle.
\end{align*}
An important observation is that if $u$ is an $f$-harmonic function on $\Sigma$, then the function $U$ defined by
\begin{align*}
  U(p,t)=u(\phi_t(p))
\end{align*}
is an ancient caloric function on $\Mcal$ (see Subsection~\ref{subsec:proof-main2}). We denote by $\Hcal^\infty_f(\Sigma)$ the space of bounded $f$-harmonic functions on $\Sigma$. The above correspondence gives a linear injection from $\Hcal^\infty_f(\Sigma)$ into $\Pcal_0(\Mcal)$, and hence
\begin{align}\label{eq:translator-dimension}
  \dim\Hcal^\infty_f(\Sigma)\leq\dim\Pcal_0(\Mcal).
\end{align}

If $\lambda(X)<\infty$, then $X$ is properly immersed by a result of Chini \cite[Lemma 24]{Chini20} (see Subsection~\ref{subsec:proof-main2}). Thus $\Mcal$ is proper in spacetime by Lemma~\ref{lem:translator-properness} below. Applying Theorem~\ref{thm:cm20-dimension} with $d=1$, we obtain
\begin{align}\label{eq:translator-dimension-rough}
  \dim\Pcal_0(\Mcal)\leq\dim\Pcal_1(\Mcal)\leq C_n\lambda(X). 
\end{align}
The dimension estimates \eqref{eq:translator-dimension} and \eqref{eq:translator-dimension-rough} can be used to control the topology at infinity of translators through the theory of Li and Tam \cite{LiTam92}. Its weighted version, developed by Impera and Rimoldi \cite[Theorem 4]{ImperaRimoldi15}, states that the number of non-$f$-parabolic ends of a complete weighted Riemannian manifold $M$ is bounded above by the dimension of the space of bounded $f$-harmonic functions with finite weighted Dirichlet energy. In particular, if every end of $M$ is non-$f$-parabolic, then
\begin{align}\label{eq:ends-dimension}
  e(M)\leq\dim\Hcal^\infty_f(M),
\end{align}
where $e(M)$ denotes the number of ends of $M$. We will discuss the weighted Li--Tam theory in more detail in Subsection~\ref{subsec:weighted-preliminaries}.

For a complete translator $X:\Sigma^n\to\R^m$ with $n\geq 2$, the non-$f$-parabolicity of every end is automatic. This property was stated by Impera and Rimoldi \cite[Remark 3.5]{ImperaRimoldi24} for translating hypersurfaces. Their argument for non-$f$-parabolicity applies in arbitrary codimension once the infinite $f$-volume of ends is known. Consequently, formally combining \eqref{eq:translator-dimension}, \eqref{eq:translator-dimension-rough} and \eqref{eq:ends-dimension}, we obtain the following proposition. 

\begin{proposition}
  There exists a constant $C_n>0$ depending only on $n$ such that if $X:\Sigma^n\to\R^m$ is a complete translator with $n\geq2$ and $\lambda(X)<\infty$, then
  \begin{align}\label{eq:ends-entropy-rough}
    e(\Sigma)\leq C_n\lambda(X).
  \end{align}
\end{proposition}

For a more restricted class of translators, a more explicit bound can be immediately deduced from the results of Gama, Mart\'in and M{\o}ller \cite[Theorem 1.4 and Lemma 4.8]{GamaMartinMoller}. Namely, if $X:\Sigma^2\to\R^3$ is a complete embedded translator contained in a slab and having finite genus and finite entropy, then
\begin{align*}
  e(\Sigma)\leq2\lambda(X).
\end{align*}

%------------------------------------------------------------------------------
\subsection{Main results}

There are two issues concerning the argument leading to \eqref{eq:ends-entropy-rough}. First, the constant $C_n$ in \eqref{eq:ends-entropy-rough} comes from the dimension estimate \eqref{eq:cm20-dimension} of Colding and Minicozzi, which is not necessarily sharp for bounded ancient caloric functions. Second, the argument of Impera and Rimoldi for the non-$f$-parabolicity of translator ends relies on the fact that every end has infinite $f$-volume. However, there seems to be a gap in the proof of this fact \cite[Proposition 3.4]{ImperaRimoldi24}. See Remark~\ref{rem:gap-IR24} for details. 

In this article, we address both issues by establishing a sharp dimension estimate for bounded ancient caloric functions (Theorem~\ref{thm:main1}) and giving an alternative proof of the infinite $f$-volume property of translator ends in dimension at least two (Theorem~\ref{thm:infinite-f-volume}), thereby proving the non-$f$-parabolicity of every such end (Corollary~\ref{cor:non-f-parabolicity}). As a consequence, we improve \eqref{eq:ends-entropy-rough} to a sharp estimate for the number of ends of translators (Theorem~\ref{thm:main2}).

\begin{theorem}\label{thm:main1}
  If $\Mcal=\{F_t:\Sigma^n\to\R^m\}_{t<0}$ is an ancient mean curvature flow that is proper in spacetime and satisfies
  \begin{align*}
    \lambda(F_t)\leq\lambda_0<\infty
  \end{align*}
  for all $t<0$, then
  \begin{align*}
    \dim\Pcal_0(\Mcal)\leq\lambda_0.
  \end{align*}
\end{theorem}

The estimate in Theorem~\ref{thm:main1} is sharp. Indeed, for the stationary mean curvature flow of an $n$-dimensional affine plane, we have $\lambda_0=1$ and hence $\dim\Pcal_0(\Mcal)=1$. 

As an immediate consequence of Theorem~\ref{thm:main1}, we obtain the following Liouville-type theorem.

\begin{corollary}\label{cor:liouville}
  Let $\Mcal=\{F_t:\Sigma^n\to\R^m\}_{t<0}$ be an ancient mean curvature flow that is proper in spacetime. If
  \begin{align*}
    \sup_{t<0}\lambda(F_t)<2,
  \end{align*}
  then every bounded ancient caloric function on $\Mcal$ is constant.
\end{corollary}

Corollary~\ref{cor:liouville} can be regarded as a parabolic counterpart of the Liouville-type theorem of Li and Wang \cite[Theorem 5.4]{LiWang99}, which asserts, in particular, that every bounded harmonic function on a complete minimal submanifold in Euclidean space with density at infinity strictly less than two is constant. 

We now return to the problem of estimating the number of ends of translators. As observed in Subsection~\ref{subsec:rough-ends}, the ancient mean curvature flow associated with a complete translator of finite entropy is proper in spacetime. Thus Theorem~\ref{thm:main1} is applicable. Combining Theorem~\ref{thm:main1} with \eqref{eq:translator-dimension} and \eqref{eq:ends-dimension}, and establishing the non-$f$-parabolicity of translator ends in arbitrary codimension (Corollary~\ref{cor:non-f-parabolicity}), we obtain our second main theorem.

\begin{theorem}\label{thm:main2}
  If $X:\Sigma^n\to\R^m$ is a complete translator with $n\geq2$ and $\lambda(X)<\infty$, then
  \begin{align*}
    e(\Sigma)\leq\lambda(X).
  \end{align*}
\end{theorem}

The estimate in Theorem~\ref{thm:main2} is sharp, as equality holds for an $n$-dimensional affine plane parallel to the translating direction.

It can be regarded as a translator analogue of the result of Chen \cite[Theorem 2.1]{Chen95}, who bounded the number of ends of a properly immersed minimal submanifold of dimension at least two in Euclidean space by its density at infinity, which coincides with the entropy in this setting.

%------------------------------------------------------------------------------
\subsection*{Acknowledgements}

The author would like to thank Yohei Sakurai for helpful discussions. The author is supported by JSPS KAKENHI Grant Number 23K03105.

%==============================================================================
\section{Sharp dimension estimate for bounded ancient caloric functions}
%==============================================================================

The aim of this section is to prove Theorem~\ref{thm:main1}. Throughout this section, let $\Mcal=\{F_t:\Sigma^n\to\R^m\}_{t<0}$ be an ancient mean curvature flow that is proper in spacetime and satisfies
\begin{align*}
  \lambda(F_t)\leq\lambda_0<\infty
\end{align*}
for all $t<0$.

%------------------------------------------------------------------------------
\subsection{Monotonicity of Gaussian integrals}

We first give a useful characterization of properness in spacetime.

\begin{lemma}\label{lem:spacetime-properness}
  For an ancient mean curvature flow $\Mcal=\{F_t:\Sigma^n\to\R^m\}_{t<0}$, the following conditions are equivalent:
  \begin{enumerate}
    \item $\Mcal$ is proper in spacetime.
    \item For any compact time interval $[a,b]\subset(-\infty,0)$ and any $R>0$, there exists a compact subset $D\subset\Sigma$ such that
    \begin{align*}
      F_t^{-1}(\overline{B_R(0)})\subset D
    \end{align*}
    for all $t\in[a,b]$, where $B_R(0)$ denotes the open Euclidean ball of radius $R$ centered at the origin in $\R^m$.
  \end{enumerate}
\end{lemma}

\begin{proof}
  Suppose that (1) holds. Fix a compact time interval
  $[a,b]\subset(-\infty,0)$ and $R>0$.
  By properness of $\widehat{F}$, the set
  \begin{align*}
    \widehat{F}^{-1}(\overline{B_R(0)}\times[a,b])
  \end{align*}
  is compact. Its projection onto $\Sigma$ gives a compact
  subset $D\subset\Sigma$ which contains
  $F_t^{-1}(\overline{B_R(0)})$ for all $t\in[a,b]$.

  Conversely, suppose that (2) holds.
  Let $D'$ be a compact subset of $\R^m\times(-\infty,0)$.
  Choose a sufficiently large $R>0$ and a compact time
  interval $[a,b]\subset(-\infty,0)$ so that
  \begin{align*}
    D'\subset\overline{B_R(0)}\times[a,b].
  \end{align*}
  By (2), there exists a compact subset $D\subset\Sigma$
  such that
  \begin{align*}
    \widehat{F}^{-1}(D')
    \subset D\times[a,b].
  \end{align*}
  Since $\widehat{F}^{-1}(D')$ is closed, it is compact.
  Hence $\widehat{F}$ is proper.
\end{proof}

For $(x_0,t_0)\in\R^m\times(-\infty,0)$, we define the \emph{Gaussian density} centered at $(x_0,t_0)$ by
\begin{align*}
  \rho_{x_0,t_0}(p,t)
  &:=(4\pi(t_0-t))^{-n/2}
  e^{-\frac{|F_t(p)-x_0|^2}{4(t_0-t)}}
\end{align*}
for $(p,t)\in\Sigma\times(-\infty,t_0)$. By the entropy bound, we have
\begin{align*}
  \int_\Sigma\rho_{x_0,t_0}\,d\mu_t
  \leq\lambda(F_t)\leq\lambda_0<\infty 
\end{align*}
for all $t<t_0$, where $d\mu_t$ is the volume element induced by $F_t$.

Following \cite[(3.2) and (3.3)]{ColdingMinicozzi20}, for $U,W\in\Pcal_0(\Mcal)$ and $t<t_0$, we define
\begin{align*}
  J_t^{x_0,t_0}(U,W)
  &:=\int_\Sigma UW\rho_{x_0,t_0}\,d\mu_t, \\
  I_U^{x_0,t_0}(t)
  &:=J_t^{x_0,t_0}(U,U). 
\end{align*}
By the boundedness of $U$, $W$ and the entropy, both quantities are finite, with
\begin{align}
  0\leq I_U^{x_0,t_0}(t)\leq\lambda_0\|U\|_\infty^2, \label{eq:gaussian-uniform-bound}
\end{align}
where $\|U\|_\infty$ is the supremum of $|U|$ on $\Sigma\times(-\infty,0)$.

Next, we recall the weighted Huisken monotonicity formula in a form suitable for our setting (cf.~\cite[Theorem~4.13]{Ecker04}). Let $v:\Sigma\times(-\infty,t_0)\to\R$ be a smooth function with spatial support contained in a compact subset of $\Sigma$ uniformly on every compact time interval, i.e., for any compact time interval $[a,b]\subset(-\infty,t_0)$, there exists a compact subset $D\subset\Sigma$ such that
\begin{align*}
  \supp v(\cdot,t)\subset D
\end{align*}
for all $t\in[a,b]$. This support condition justifies differentiation under the integral sign and integration by parts. Thus, writing $\rho=\rho_{x_0,t_0}$ for simplicity, we have
\begin{align*}
  \frac{d}{dt}\int_\Sigma v\rho\,d\mu_t
  =\int_\Sigma(\partial_t-\Delta_{g_t})v\,\rho\,d\mu_t-\int_\Sigma v
  \left|H_t+\frac{(F_t-x_0)^\perp}{2(t_0-t)}\right|^2\rho\,d\mu_t. 
\end{align*}
In particular, if $v\geq0$, then
\begin{align}
  \frac{d}{dt}\int_\Sigma v\rho\,d\mu_t
  \leq\int_\Sigma(\partial_t-\Delta_{g_t})v\,\rho\,d\mu_t.
  \label{eq:weighted-huisken-inequality}
\end{align}

Properness in spacetime allows us to construct cutoff functions satisfying the above support condition and apply \eqref{eq:weighted-huisken-inequality} to prove the following lemma. 

\begin{lemma}\label{lem:gaussian-monotonicity}
  For any $(x_0,t_0)\in\R^m\times(-\infty,0)$ and $U\in\Pcal_0(\Mcal)$, we have
  \begin{align*}
    I_U^{x_0,t_0}(t_2)\leq I_U^{x_0,t_0}(t_1)
  \end{align*}
  for all $t_1<t_2<t_0$. Moreover, the limit
  \begin{align*}
    I_U^{x_0,t_0}(-\infty):=\lim_{t\to-\infty}I_U^{x_0,t_0}(t)
  \end{align*}
  exists and is finite.
\end{lemma}

\begin{proof}
  Since $U$ is caloric, we have
  \begin{align*}
    (\partial_t-\Delta_{g_t})U^2=-2|\nabla U|^2\leq0.
  \end{align*}
  Hence, formally, we obtain the desired monotonicity by applying \eqref{eq:weighted-huisken-inequality} to $U^2$. However, since $U^2$ does not necessarily satisfy the support condition above, we need a cutoff argument. 

  Choose a cutoff function $\eta\in C_c^\infty(\R^m)$ such that $0\leq\eta\leq1$, $\eta\equiv1$ on $B_1(0)$ and $\eta\equiv0$ outside $B_2(0)$. For $R>0$, set
  \begin{align*}
    \eta_R(p,t):=\eta\left(\frac{F_t(p)}{R}\right).
  \end{align*}
  By Lemma~\ref{lem:spacetime-properness}, for any compact time interval $[a,b]\subset(-\infty,t_0)$, there exists a compact subset $D\subset\Sigma$ such that
  \begin{align*}
    \supp\eta_R(\cdot,t)
    \subset F_t^{-1}(\overline{B_{2R}(0)})
    \subset D
  \end{align*}
  for all $t\in[a,b]$. Thus, $\eta_R$ has spatial support contained in a compact subset of $\Sigma$ uniformly on every compact time interval, and so does $\eta_R^2U^2$. By the definition of $\eta_R$, we have
  \begin{align*}
    |\nabla\eta_R|\leq\frac{C}{R},\quad
    |(\partial_t-\Delta_{g_t})\eta_R|\leq\frac{C}{R^2},
  \end{align*}
  where $C>0$ is a constant depending only on $n$ and $\eta$. In the following, $C$ may change from line to line. Using these estimates and Young's inequality, we compute 
  \begin{align*}
    (\partial_t-\Delta_{g_t})(\eta_R^2U^2)
    &=-2\eta_R^2|\nabla U|^2
    +2\eta_R U^2(\partial_t-\Delta_{g_t})\eta_R\\
    &\quad-2U^2|\nabla\eta_R|^2
    -8\eta_R U\langle\nabla\eta_R,\nabla U\rangle\\
    &\leq 2\eta_R U^2(\partial_t-\Delta_{g_t})\eta_R
    +6U^2|\nabla\eta_R|^2\\
    &\leq\frac{C}{R^2}\|U\|_\infty^2.
  \end{align*}
  Applying \eqref{eq:weighted-huisken-inequality} to $v=\eta_R^2U^2$ and using the entropy bound, we obtain
  \begin{align*}
    \frac{d}{dt}\int_\Sigma\eta_R^2U^2\rho\,d\mu_t
    \leq\frac{C\lambda_0}{R^2}\|U\|_\infty^2.
  \end{align*}
  Integration over $[t_1,t_2]$ with $t_1<t_2<t_0$ gives
  \begin{align*}
    \int_\Sigma(\eta_R^2U^2\rho)(\cdot,t_2)\,d\mu_{t_2}-\int_\Sigma(\eta_R^2U^2\rho)(\cdot,t_1)\,d\mu_{t_1}\leq\frac{C\lambda_0}{R^2}\|U\|_\infty^2(t_2-t_1).
  \end{align*}
  Since $0\leq\eta_R\leq1$ and $\eta_R\to1$ pointwise as $R\to\infty$, the dominated convergence theorem gives
  \begin{align*}
    I_U^{x_0,t_0}(t_2)\leq I_U^{x_0,t_0}(t_1).
  \end{align*}
  The existence and finiteness of the backward limit immediately follow from the monotonicity and boundedness of $I_U^{x_0,t_0}(t)$.
\end{proof}

%------------------------------------------------------------------------------
\subsection{Independence of the backward limit from the spacetime center}

\begin{lemma}\label{lem:center-independence}
  For every $U\in\Pcal_0(\Mcal)$, the limit $I_U^{x_0,t_0}(-\infty)$ is independent of the spacetime center $(x_0,t_0)$.
\end{lemma}

\begin{proof}
  Fix two spacetime centers $(x_0,t_0),(x_1,t_1)\in\R^m\times(-\infty,0)$. Without loss of generality, we assume that $t_0\leq t_1$. By the definition of $I_U^{x_0,t_0}(t)$, we have
  \begin{align*}
    |I_U^{x_0,t_0}(t)-I_U^{x_1,t_1}(t)|
    \leq\|U\|_\infty^2\int_\Sigma|\rho_{x_0,t_0}-\rho_{x_1,t_1}|\,d\mu_t
  \end{align*}
  for all $t<t_0$. Thus, it suffices to show that
  \begin{align*}
    \lim_{t\to-\infty}\int_\Sigma|\rho_{x_0,t_0}-\rho_{x_1,t_1}|\,d\mu_t=0.
  \end{align*}

  To this end, we estimate the derivatives of the Gaussian density with respect to the spacetime center. Setting $\tau:=t_0-t$, we have
  \begin{align*}
    \onabla_{x_0}\rho_{x_0,t_0}
    &=\frac{F_t-x_0}{2\tau}\rho_{x_0,t_0},\\
    \partial_{t_0}\rho_{x_0,t_0}
    &=\left(-\frac{n}{2\tau}+\frac{|F_t-x_0|^2}{4\tau^2}\right)\rho_{x_0,t_0},
  \end{align*}
  where $\onabla_{x_0}$ denotes the Euclidean gradient with respect to $x_0$. Setting $s:=|F_t-x_0|/\sqrt{\tau}$, we obtain
  \begin{align*}
    \sqrt{\tau}|\onabla_{x_0}\rho_{x_0,t_0}|+\tau|\partial_{t_0}\rho_{x_0,t_0}|
    \leq C_n(4\pi\tau)^{-n/2}(1+s+s^2)e^{-s^2/4}.
  \end{align*}
  Since $(1+s+s^2)e^{-s^2/4}\leq Ce^{-s^2/8}$ for $s\geq0$, it follows that
  \begin{align*}
    \sqrt{\tau}|\onabla_{x_0}\rho_{x_0,t_0}|+\tau|\partial_{t_0}\rho_{x_0,t_0}|
    \leq C_n(8\pi\tau)^{-n/2}e^{-\frac{|F_t-x_0|^2}{8\tau}},
  \end{align*}
  where $C_n>0$ is a constant depending only on $n$, which may change from line to line. Hence, by the entropy bound,
  \begin{align}
    \int_\Sigma|\onabla_{x_0}\rho_{x_0,t_0}|\,d\mu_t
    &\leq\frac{C_n\lambda_0}{\sqrt{\tau}}, \label{eq:center-spatial-gradient}\\
    \int_\Sigma|\partial_{t_0}\rho_{x_0,t_0}|\,d\mu_t
    &\leq\frac{C_n\lambda_0}{\tau}. \label{eq:center-time-derivative}
  \end{align}

  Next, we estimate the change of the Gaussian density with respect to the spatial center. Set $x_r:=x_0+r(x_1-x_0)$ for $r\in[0,1]$. By the fundamental theorem of calculus, we have
  \begin{align*}
    \rho_{x_1,t_0}-\rho_{x_0,t_0}
    =\int_0^1\left.\langle\onabla_x\rho_{x,t_0},x_1-x_0\rangle\right|_{x=x_r}\,dr.
  \end{align*}
  Hence, by Tonelli's theorem and \eqref{eq:center-spatial-gradient}, we obtain
  \begin{align*}
    \int_\Sigma|\rho_{x_1,t_0}-\rho_{x_0,t_0}|\,d\mu_t
    &\leq |x_1-x_0|\int_0^1\int_\Sigma\left.|\onabla_x\rho_{x,t_0}|\right|_{x=x_r}\,d\mu_t\,dr\\
    &\leq\frac{C_n\lambda_0|x_1-x_0|}{\sqrt{t_0-t}}.
  \end{align*}

  Similarly, for the temporal center, we have
  \begin{align*}
    \rho_{x_1,t_1}-\rho_{x_1,t_0}
    =\int_{t_0}^{t_1}\partial_r\rho_{x_1,r}\,dr.
  \end{align*}
  Tonelli's theorem and \eqref{eq:center-time-derivative} then yield
  \begin{align*}
    \int_\Sigma|\rho_{x_1,t_1}-\rho_{x_1,t_0}|\,d\mu_t
    &\leq\int_{t_0}^{t_1}\int_\Sigma|\partial_r\rho_{x_1,r}|\,d\mu_t\,dr\\
    &\leq C_n\lambda_0\int_{t_0}^{t_1}\frac{1}{r-t}\,dr\\
    &\leq\frac{C_n\lambda_0(t_1-t_0)}{t_0-t}.
  \end{align*}

  Combining the above estimates, we conclude that
  \begin{align*}
    \int_\Sigma|\rho_{x_0,t_0}-\rho_{x_1,t_1}|\,d\mu_t
    &\leq\int_\Sigma|\rho_{x_0,t_0}-\rho_{x_1,t_0}|\,d\mu_t+\int_\Sigma|\rho_{x_1,t_0}-\rho_{x_1,t_1}|\,d\mu_t\\
    &\leq C_n\lambda_0\left(\frac{|x_1-x_0|}{\sqrt{t_0-t}}+\frac{t_1-t_0}{t_0-t}\right)
    \to0\quad(t\to-\infty). 
  \end{align*}
  This proves the desired independence.
\end{proof}

We denote the common backward limit by
\begin{align*}
  I_U(-\infty):=\lim_{t\to-\infty}I_U^{x_0,t_0}(t).
\end{align*}

%------------------------------------------------------------------------------
\subsection{Sharp pointwise estimate for the backward limit}

The following estimate is the key to the proof of Theorem~\ref{thm:main1}.

\begin{proposition}\label{prop:sharp-pointwise}
  For every $U\in\Pcal_0(\Mcal)$, we have
  \begin{align*}
    \|U\|_\infty^2\leq I_U(-\infty)\leq\lambda_0\|U\|_\infty^2.
  \end{align*}
\end{proposition}

\begin{proof}
  The upper bound follows from \eqref{eq:gaussian-uniform-bound}. To prove the lower bound, fix an arbitrary point $(p,t_0)\in\Sigma\times(-\infty,0)$ and, for $t<t_0$, set
  \begin{align*}
    x_0:=F_{t_0}(p),\quad \tau:=t_0-t.
  \end{align*}
  We first show that
  \begin{align*}
    U(p,t_0)^2\leq\liminf_{t\uparrow t_0}I_U^{x_0,t_0}(t).
  \end{align*}

  Take normal coordinates $y=(y^1,\ldots,y^n)$ around $p$ with respect to $g_{t_0}$, so that
  \begin{align*}
    y(p)=0,\quad (g_{t_0})_{ij}(p)=\delta_{ij}.
  \end{align*}
  We identify the coordinate neighborhood with $B_\delta(0)\subset\R^n$ for some $\delta>0$. For each fixed $z=(z^1,\ldots,z^n)\in\R^n$, Taylor's theorem gives
  \begin{align*}
    F_{t_0-\tau}(\sqrt{\tau}z)
    &=F_{t_0}(\sqrt{\tau}z)+O(\tau)\\
    &=x_0+\sqrt{\tau}\sum_{i=1}^n\frac{\partial F_{t_0}}{\partial y^i}(0)z^i+O(\tau) \quad \text{as } \tau\downarrow0, 
  \end{align*}
  where the constants in $O(\tau)$ may depend on $z$. Hence,
  \begin{align*}
    \frac{F_{t_0-\tau}(\sqrt{\tau}z)-x_0}{\sqrt{\tau}}
    \to\sum_{i=1}^n\frac{\partial F_{t_0}}{\partial y^i}(0)z^i \quad \text{as } \tau\downarrow0. 
  \end{align*}
  Since
  \begin{align*}
    \left\langle\frac{\partial F_{t_0}}{\partial y^i}(0),\frac{\partial F_{t_0}}{\partial y^j}(0)\right\rangle
    =(g_{t_0})_{ij}(0)=\delta_{ij},
  \end{align*}
  it follows that
  \begin{align}\label{eq:rescaled-position-limit}
    \lim_{\tau\downarrow0}\frac{|F_{t_0-\tau}(\sqrt{\tau}z)-x_0|^2}{\tau}
    =|z|^2.
  \end{align}

  Since the integrand of $I_U^{x_0,t_0}(t)$ is nonnegative, restricting the integral to the coordinate neighborhood yields
  \begin{align*}
    I_U^{x_0,t_0}(t_0-\tau)
    \geq(4\pi\tau)^{-n/2}\int_{B_\delta(0)}
    U(y,t_0-\tau)^2e^{-\frac{|F_{t_0-\tau}(y)-x_0|^2}{4\tau}}
    \sqrt{\det g_{t_0-\tau}(y)}\,dy.
  \end{align*}
  The change of variables $y=\sqrt{\tau}z$ gives
  \begin{align*}
    I_U^{x_0,t_0}(t_0-\tau)
    \geq(4\pi)^{-n/2}\int_{B_{\delta/\sqrt{\tau}}(0)}h_\tau(z)\,dz,
  \end{align*}
  where
  \begin{align*}
    h_\tau(z):=U(\sqrt{\tau}z,t_0-\tau)^2
    e^{-\frac{|F_{t_0-\tau}(\sqrt{\tau}z)-x_0|^2}{4\tau}}
    \sqrt{\det g_{t_0-\tau}(\sqrt{\tau}z)}.
  \end{align*}
  We extend $h_\tau$ by zero outside $B_{\delta/\sqrt{\tau}}(0)$. For each fixed $z\in\R^n$, the continuity of $U$ and $g_t$ implies that
  \begin{align*}
    U(\sqrt{\tau}z,t_0-\tau)^2\to U(p,t_0)^2, \quad \sqrt{\det g_{t_0-\tau}(\sqrt{\tau}z)}\to1 \quad \text{as } \tau\downarrow0. 
  \end{align*}
  Combining these limits with \eqref{eq:rescaled-position-limit}, we obtain
  \begin{align*}
    h_\tau(z)\to U(p,t_0)^2e^{-|z|^2/4} \quad \text{as } \tau\downarrow0. 
  \end{align*}
  Since $h_\tau$ is nonnegative, Fatou's lemma yields
  \begin{align*}
    \liminf_{\tau\downarrow0}I_U^{x_0,t_0}(t_0-\tau)
    \geq(4\pi)^{-n/2}\int_{\R^n}U(p,t_0)^2e^{-|z|^2/4}\,dz
    =U(p,t_0)^2.
  \end{align*}

  By Lemmas~\ref{lem:gaussian-monotonicity} and \ref{lem:center-independence}, we obtain
  \begin{align*}
    U(p,t_0)^2
    \leq\liminf_{t\uparrow t_0}I_U^{x_0,t_0}(t)
    \leq I_U^{x_0,t_0}(-\infty)
    =I_U(-\infty).
  \end{align*}
  Since $(p,t_0)\in\Sigma\times(-\infty,0)$ was arbitrary, taking the supremum over $\Sigma\times(-\infty,0)$ yields the desired lower bound.
\end{proof}

%------------------------------------------------------------------------------
\subsection{Proof of Theorem~\ref{thm:main1}}

We first construct an inner product on $\Pcal_0(\Mcal)$ by taking the backward limit of $J_t^{x_0,t_0}$. For $U,W\in\Pcal_0(\Mcal)$, by the polarization identity, we have
\begin{align*}
  J_t^{x_0,t_0}(U,W)
  =\frac{1}{4}\left(I_{U+W}^{x_0,t_0}(t)-I_{U-W}^{x_0,t_0}(t)\right).
\end{align*}
Since $U+W,U-W\in\Pcal_0(\Mcal)$, it follows from Lemmas~\ref{lem:gaussian-monotonicity} and \ref{lem:center-independence} that the backward limit of $J_t^{x_0,t_0}(U,W)$ exists and is independent of the spacetime center. Thus, we define
\begin{align*}
  J_{-\infty}(U,W)
  &:=\lim_{t\to-\infty}J_t^{x_0,t_0}(U,W)\\
  &=\frac{1}{4}\left(I_{U+W}(-\infty)-I_{U-W}(-\infty)\right).
\end{align*}
Since $J_t^{x_0,t_0}$ is symmetric and bilinear for each $t<t_0$, so is $J_{-\infty}$. Moreover, by Proposition~\ref{prop:sharp-pointwise}, we have
\begin{align*}
  J_{-\infty}(U,U)=I_U(-\infty)\geq\|U\|_\infty^2\geq0.
\end{align*}
In particular, $J_{-\infty}(U,U)=0$ if and only if $U\equiv0$. Hence $J_{-\infty}$ defines an inner product on $\Pcal_0(\Mcal)$.

\begin{proof}[Proof of Theorem~\ref{thm:main1}]
  Let $\Ucal$ be an arbitrary $\ell$-dimensional subspace of $\Pcal_0(\Mcal)$ and let $U_1,\ldots,U_\ell$ be an orthonormal basis of $\Ucal$ with respect to $J_{-\infty}$. As in \cite{ColdingMinicozzi20}, we consider the trace of the Bergman kernel 
  \begin{align*}
    K(p,t):=\sum_{i=1}^\ell U_i(p,t)^2.
  \end{align*}
  Then 
  \begin{align}\label{eq:trace-bound}
    K(p,t)\leq1
  \end{align}
  for all $(p,t)\in\Sigma\times(-\infty,0)$. To see this, fix an arbitrary point $(p,t)\in\Sigma\times(-\infty,0)$. If $K(p,t)=0$, the claim is trivial. Otherwise, set
  \begin{align*}
    a_i:=\frac{U_i(p,t)}{\sqrt{K(p,t)}}
  \end{align*}
  for $i=1,\ldots,\ell$ and define $U\in\Ucal$ by
  \begin{align*}
    U:=\sum_{i=1}^\ell a_iU_i.
  \end{align*}
  By the definition of $a_i$, we have
  \begin{align*}
    \sum_{i=1}^\ell a_i^2=1,\quad
    U(p,t)=\sqrt{K(p,t)}.
  \end{align*}
  The orthonormality of $\{U_i\}_{i=1}^\ell$ gives
  \begin{align*}
    I_U(-\infty)
    =J_{-\infty}(U,U)
    =\sum_{i,j=1}^\ell a_ia_jJ_{-\infty}(U_i,U_j)
    =\sum_{i=1}^\ell a_i^2=1.
  \end{align*}
  Therefore, by Proposition~\ref{prop:sharp-pointwise},
  \begin{align*}
    K(p,t)=U(p,t)^2\leq\|U\|_\infty^2\leq I_U(-\infty)=1.
  \end{align*}
  Since $(p,t)$ was arbitrary, this proves \eqref{eq:trace-bound}.

  We now estimate $\ell$. Fix a spacetime center $(x_0,t_0)\in\R^m\times(-\infty,0)$. By the orthonormality of $\{U_i\}_{i=1}^\ell$ and \eqref{eq:trace-bound}, we obtain
  \begin{align*}
    \ell
    =\sum_{i=1}^\ell J_{-\infty}(U_i,U_i)
    =\lim_{t\to-\infty}\int_\Sigma K\rho_{x_0,t_0}\,d\mu_t\leq\lim_{t\to-\infty}\int_\Sigma\rho_{x_0,t_0}\,d\mu_t
    \leq\lambda_0. 
  \end{align*}
  As $\Ucal$ was arbitrary, it follows that
  \begin{align*}
    \dim\Pcal_0(\Mcal)\leq\lambda_0.
  \end{align*}
  This completes the proof of Theorem~\ref{thm:main1}.
\end{proof}

\begin{remark}
  For ancient caloric functions of polynomial growth, the Gaussian $L^2$ norm may diverge as $t\to-\infty$. Accordingly, Colding and Minicozzi \cite{ColdingMinicozzi20} work with time-dependent Gaussian inner products, combining a doubling argument (Lemma 3.9), a localization inequality (Lemma 3.14) and a local mean value inequality (Lemma 4.1). In contrast, the boundedness of ancient caloric functions allows us to construct the inner product at infinity $J_{-\infty}$ and obtain the sharp estimate
  \begin{align*}
    \|U\|_\infty^2\leq J_{-\infty}(U,U).
  \end{align*}
  This estimate yields \eqref{eq:trace-bound} directly, without resorting to the above arguments. 
\end{remark}

%------------------------------------------------------------------------------
\subsection{Sharp Liouville-type theorem}

\begin{proof}[Proof of Corollary~\ref{cor:liouville}]
  Since the constant functions belong to $\Pcal_0(\Mcal)$, by Theorem~\ref{thm:main1}, we have
  \begin{align*}
    1\leq\dim\Pcal_0(\Mcal)\leq\sup_{t<0}\lambda(F_t)<2.
  \end{align*}
  Hence $\dim\Pcal_0(\Mcal)=1$, which implies that every bounded ancient caloric function on $\Mcal$ is constant.
\end{proof}

To show that the threshold $2$ in Corollary~\ref{cor:liouville} is optimal, we first verify the following fact.

\begin{lemma}\label{lem:translator-properness}
  Let $X:\Sigma^n\to\R^m$ be a properly immersed translator. Then the associated ancient translating mean curvature flow
  is proper in spacetime.
\end{lemma}

\begin{proof}
  Since $X$ is proper, $\Sigma$ is complete with respect to the induced metric. As in Subsection~\ref{subsec:rough-ends}, let $\{\phi_t\}_{t\in\R}$ be the one-parameter group of diffeomorphisms generated by $-V^\top$ and set
  \begin{align*}
    F_t=X\circ\phi_t+tV.
  \end{align*}
  We define the maps $\Phi:\Sigma\times(-\infty,0)\to\Sigma\times(-\infty,0)$ and $T:\R^m\times(-\infty,0)\to\R^m\times(-\infty,0)$ by
  \begin{align*}
    \Phi(p,t):=(\phi_t(p),t),\quad
    T(x,t):=(x+tV,t).
  \end{align*}
  Both $\Phi$ and $T$ are diffeomorphisms. Since $X$ is proper, so is $X\times\id$. Recalling that $\widehat{F}(p,t)=(F_t(p),t)$, we have
  \begin{align*}
    \widehat{F}=T\circ(X\times\id)\circ\Phi.
  \end{align*}
  Hence $\widehat{F}$ is proper, which proves the lemma.
\end{proof}

The following example shows the optimality of the threshold in Corollary~\ref{cor:liouville}.

\begin{example}
  Let
  \begin{align*}
    \Gamma:=\{(x,-\log\cos x)\in\R^2\mid |x|<\pi/2\}
  \end{align*}
  be the \emph{grim reaper} and consider the \emph{grim reaper cylinder} $X:\Sigma=\Gamma\times\R^{n-1}\to\R^{n+1}$ given by the standard inclusion, with translating direction $V=\mathbf{e}_2$, where $\{\mathbf{e}_\alpha\}_{\alpha=1}^{n+1}$ denotes the standard basis of $\R^{n+1}$. By \cite[Theorem 1.3]{Guang19} and the invariance of entropy under taking a product with a Euclidean factor, we have
  \begin{align*}
    \lambda(X)=\lambda(\Gamma)=2.
  \end{align*}
  Let $\Mcal=\{F_t\}_{t<0}$ be the associated ancient translating mean curvature flow. Since $X$ is proper, Lemma~\ref{lem:translator-properness} implies that $\Mcal$ is proper in spacetime. By the translation invariance of entropy, we have
  \begin{align*}
    \lambda(F_t)=\lambda(X)=2
  \end{align*}
  for all $t<0$.
  
  Since $(\partial_t-\Delta_{g_t})F_t=0$, the first coordinate function
  \begin{align*}
    U(p,t):=\langle F_t(p),\mathbf{e}_1\rangle
  \end{align*}
  is an ancient caloric function on $\Mcal$. Moreover, $U$ is nonconstant and satisfies $|U|<\pi/2$. Thus, by Theorem~\ref{thm:main1}, we obtain
  \begin{align*}
    2\leq\dim\Pcal_0(\Mcal)\leq\lambda(X)=2,
  \end{align*}
  and hence
  \begin{align*}
    \Pcal_0(\Mcal)=\operatorname{span}_{\R}\{1,U\}.
  \end{align*}
  This also gives an equality case of the dimension estimate in Theorem~\ref{thm:main1}.
\end{example}

%==============================================================================
\section{Sharp estimate for the number of ends of translators}
%==============================================================================

In this section, we prove Theorem~\ref{thm:main2}. We begin with some preliminary results on weighted Riemannian manifolds, including the weighted Li--Tam theory, before turning to translators. 

%------------------------------------------------------------------------------
\subsection{Preliminaries on weighted manifolds and Li--Tam theory}\label{subsec:weighted-preliminaries}

For a complete weighted Riemannian manifold $(M,g,e^{-f}d\mu)$ with a smooth weight function $f$, the weighted volume element and the associated drift Laplacian are denoted by
\begin{align*}
  d\mu_f=e^{-f}d\mu,\quad
  \Delta_f=\Delta-\langle\nabla f,\nabla\cdot\rangle,
\end{align*}
respectively.

We first recall the following result of Cavalcante, de Lima and Santos, which extends Yau's result \cite[Corollary, p.~660]{Yau76} to weighted manifolds.

\begin{lemma}[{\cite[Lemma 2]{CavalcanteDeLimaSantos16}}]\label{lem:weighted-yau}
  Let $(M,g,e^{-f}d\mu)$ be a complete weighted Riemannian manifold and let $v\in C^\infty(M)$. If $\Delta_f v$ does not change sign on $M$ and
  \begin{align*}
    \int_M|\nabla v|\,d\mu_f<\infty,
  \end{align*}
  then $\Delta_f v\equiv0$ on $M$.
\end{lemma}

Using this lemma, we establish the following maximum principle.

\begin{lemma}\label{lem:weighted-maximum-principle}
  Let $(M,g,e^{-f}d\mu)$ be a complete weighted Riemannian manifold and let $E\subset M$ be an open subset with compact nonempty boundary. Suppose that $u\in C^\infty(E)\cap C^0(\overline{E})$ satisfies $\Delta_f u\geq0$ on $E$ and
  \begin{align*}
    \int_E|\nabla u|\,d\mu_f<\infty.
  \end{align*}
  Then
  \begin{align*}
    \sup_E u\leq\max_{\partial E}u.
  \end{align*}
\end{lemma}

\begin{proof}
  Choose a smooth function $\chi:\R\to\R$ satisfying
  \begin{align*}
    \chi(t)=0\ (t\leq0),\quad
    \chi(t)>0\ (t>0),\quad
    0\leq\chi'\leq1,\quad
    \chi''\geq0.
  \end{align*}
  For example, such a function is given by
  \begin{align*}
    \chi(t):=
    \begin{cases}
      \displaystyle\int_0^t e^{-1/s}\,ds & (t>0),\\
      0 & (t\leq0).
    \end{cases}
  \end{align*}
  Fix a constant $c>\max_{\partial E}u$ and define a function $v:M\to\R$ by
  \begin{align*}
    v:=
    \begin{cases}
      \chi(u-c) & \text{on }E,\\
      0 & \text{on }M\setminus E.
    \end{cases}
  \end{align*}
  Since $u$ is continuous on $\overline{E}$ and $c>\max_{\partial E}u$, the function $v$ vanishes in a neighborhood of $\partial E$. In particular, $v\in C^\infty(M)$. On $E$, we have
  \begin{align*}
    \nabla v&=\chi'(u-c)\nabla u,\\
    \Delta_f v&=\chi'(u-c)\Delta_f u
    +\chi''(u-c)|\nabla u|^2\geq0.
  \end{align*}
  Since $v\equiv0$ on $M\setminus E$, it follows that $\Delta_f v\geq0$ on $M$. Moreover, since $0\leq\chi'\leq1$, we have
  \begin{align*}
    \int_M|\nabla v|\,d\mu_f
    =\int_E|\nabla v|\,d\mu_f
    \leq\int_E|\nabla u|\,d\mu_f<\infty.
  \end{align*}
  By Lemma~\ref{lem:weighted-yau}, we have $\Delta_f v\equiv0$ on $M$. Since $v\geq0$ on $M$ and $v=0$ on $\partial E$, the strong maximum principle implies that $v\equiv0$ on $M$. The definition of $\chi$ then gives $u\leq c$ on $E$. As $c>\max_{\partial E}u$ was arbitrary, we conclude that $\sup_E u\leq\max_{\partial E}u$.
\end{proof}

Let $M$ be a complete noncompact Riemannian manifold and let $\Omega\Subset M$ be a relatively compact domain with smooth boundary. An end of $M$ with respect to $\Omega$ is an unbounded connected component of $M\setminus\overline{\Omega}$. Denote by $\Ecal_\Omega(M)$ the set of all ends of $M$ with respect to $\Omega$ and set
\begin{align*}
  e_\Omega(M):=\#\Ecal_\Omega(M). 
\end{align*}
The number of ends of $M$ is defined by
\begin{align*}
  e(M):=\sup_{\Omega\Subset M}e_\Omega(M),
\end{align*}
where the supremum is taken over all relatively compact domains with smooth boundary.

\begin{remark}
  Although Lemma~\ref{lem:weighted-maximum-principle} holds for arbitrary open subsets with compact nonempty boundary, we will apply it to ends of weighted manifolds.
\end{remark}

For a complete noncompact weighted Riemannian manifold $(M,g,e^{-f}d\mu)$, denote by $N_{f,\Omega}(M)$ the number of non-$f$-parabolic ends of $M$ with respect to $\Omega$. For the notion of non-$f$-parabolicity of ends, we refer to \cite[p.~34]{ImperaRimoldi15} or \cite[Remark 3.5]{ImperaRimoldi24}.

The following theorem is a weighted version of the theory of Li and Tam \cite{LiTam92}, developed by Impera and Rimoldi. We denote by $\Hcal^\infty_f(M)$ the space of bounded $f$-harmonic functions on $M$ and by $\Hcal^\infty_{f,D}(M)$ its subspace consisting of functions with finite weighted Dirichlet energy, that is,
\begin{align*}
  \Hcal^\infty_{f,D}(M)
  :=\left\{u\in\Hcal^\infty_f(M)\mid
  \int_M|\nabla u|^2\,d\mu_f<\infty\right\}.
\end{align*}

\begin{theorem}[{\cite[Theorem 4]{ImperaRimoldi15}}]
  Let $(M,g,e^{-f}d\mu)$ be a complete noncompact weighted Riemannian manifold. Then, for any relatively compact domain $\Omega\Subset M$ with smooth boundary, it holds that
  \begin{align*}
    N_{f,\Omega}(M)\leq\dim\Hcal^\infty_{f,D}(M).
  \end{align*}
\end{theorem}

In particular, if every end of $M$ with respect to any relatively compact domain with smooth boundary is non-$f$-parabolic, then
\begin{align*}
  e_\Omega(M)=N_{f,\Omega}(M)
  \leq\dim\Hcal^\infty_{f,D}(M)
  \leq\dim\Hcal^\infty_f(M).
\end{align*}
Taking the supremum over all such domains, we obtain
\begin{align}\label{eq:weighted-li-tam-end-bound}
  e(M)\leq\dim\Hcal^\infty_f(M).
\end{align}

To apply \eqref{eq:weighted-li-tam-end-bound} to translators, we use the following criterion for non-$f$-parabolicity, which is a special case of a result of Impera and Rimoldi.

\begin{proposition}[{\cite[Lemma 1]{ImperaRimoldi15}}]\label{prop:non-f-parabolicity-criterion}
  Suppose that a complete noncompact weighted Riemannian manifold $(M, g, e^{-f}d\mu)$ satisfies the weighted Poincar\'e inequality
  \begin{align*}
    \int_M\varphi^2\,d\mu_f\leq C\int_M|\nabla\varphi|^2\,d\mu_f
  \end{align*}
  for some constant $C>0$ and all $\varphi\in C_c^\infty(M)$. Then, for any relatively compact domain $\Omega\Subset M$ with smooth boundary, every end $E\in\Ecal_\Omega(M)$ is either non-$f$-parabolic or has finite $f$-volume.
\end{proposition}

For translators of dimension at least two, we verify the weighted Poincar\'e inequality and the infinite $f$-volume of every end in the following two subsections.

%------------------------------------------------------------------------------
\subsection{Basic properties of translators}

Given a complete translator $X:\Sigma^n\to\R^m$ with translation vector $V$, we regard $\Sigma$ as a weighted Riemannian manifold with
\begin{align*}
  f=-\langle X,V\rangle,\quad d\mu_f=e^{-f}d\mu,
\end{align*}
as in Subsection~\ref{subsec:rough-ends}. Since $H=V^\perp$ and $|V|=1$, we have 
\begin{align*}
  V=V^\top+H,\quad |V^\top|^2+|H|^2=1.
\end{align*}
By the definition of $f$, we compute 
\begin{align}\label{eq:translator-gradient}
  \nabla f=-V^\top
\end{align}
and
\begin{align*}
  \Delta f=-\langle\Delta X,V\rangle=-\langle H,V\rangle=-|H|^2.
\end{align*}
Consequently,
\begin{align*}
  |\nabla f|^2+|H|^2=1,
\end{align*}
and hence
\begin{align}\label{eq:weighted-f}
  \Delta_f f=\Delta f-|\nabla f|^2=-1.
\end{align}
Note that, by \eqref{eq:weighted-f} and the maximum principle, every translator is noncompact.

Applying $\Delta_f$ to each coordinate component of $X$ and using \eqref{eq:translator-gradient}, we obtain
\begin{align}\label{eq:weighted-position}
  \Delta_f X=\Delta X-dX(\nabla f)=H+V^\top=V.
\end{align}
Although the weighted Poincar\'e inequality of Impera and Rimoldi \cite[Theorem 1.3 (a)]{ImperaRimoldi24} is stated only for translating hypersurfaces of dimension at least two, their argument applies in arbitrary dimension and codimension. Indeed, we have
\begin{align*}
  \Delta_f e^{f/2}
  =e^{f/2}\left(\frac{1}{2}\Delta_f f+\frac{1}{4}|\nabla f|^2\right)=-\frac{1}{4}(1+|H|^2)e^{f/2}.
\end{align*}
Lemma 3.2 of \cite{ImperaRimoldi24}, applied to the positive function $e^{f/2}$, yields
\begin{align}\label{eq:weighted-poincare}
  \frac{1}{4}\int_\Sigma\varphi^2\,d\mu_f
  \leq\frac{1}{4}\int_\Sigma(1+|H|^2)\varphi^2\,d\mu_f
  \leq\int_\Sigma|\nabla\varphi|^2\,d\mu_f
\end{align}
for any $\varphi\in C_c^\infty(\Sigma)$.

It remains to show that every end of $\Sigma$ has infinite $f$-volume.

%------------------------------------------------------------------------------
\subsection{Infinite \texorpdfstring{$f$}{f}-volume and non-\texorpdfstring{$f$}{f}-parabolicity of translator ends}

The infinite $f$-volume of ends of complete translating hypersurfaces of dimension at least two was stated by Impera and Rimoldi \cite{ImperaRimoldi24}. In view of the issue discussed in Remark~\ref{rem:gap-IR24} below, we give an alternative proof based on the maximum principle (Lemma~\ref{lem:weighted-maximum-principle}), which also works in arbitrary codimension.

\begin{theorem}[{cf.~\cite[Proposition 3.4]{ImperaRimoldi24}}]\label{thm:infinite-f-volume}
  Let $X:\Sigma^n\to\R^m$ be a complete translator with $n\geq2$. Then, for any relatively compact domain $\Omega\Subset\Sigma$ with smooth boundary, every end $E\in\Ecal_\Omega(\Sigma)$ satisfies
  \begin{align*}
    \Vol_f(E):=\int_E d\mu_f=\infty.
  \end{align*}
\end{theorem}

\begin{proof}
  Suppose, to the contrary, that $\Vol_f(E)<\infty$. Let $\Pi\subset\R^m$ be the hyperplane orthogonal to $V$ and let $Y:\Sigma\to\Pi$ be the orthogonal projection of $X$ onto $\Pi$, namely,
  \begin{align*}
    Y:=X-\langle X,V\rangle V=X+fV.
  \end{align*}
  By \eqref{eq:weighted-f} and \eqref{eq:weighted-position}, we have
  \begin{align*}
    \Delta_fY=\Delta_fX+(\Delta_ff)V=0.
  \end{align*}
  For any unit vector $\xi\in\Pi$, we have $\langle Y,\xi\rangle=\langle X,\xi\rangle$. Thus,
  \begin{align*}
    \Delta_f\langle Y,\xi\rangle=0,\quad
    |\nabla\langle Y,\xi\rangle|=|\xi^\top|\leq1.
  \end{align*}
  Consequently,
  \begin{align*}
    \int_E|\nabla\langle Y,\xi\rangle|\,d\mu_f
    \leq\Vol_f(E)<\infty.
  \end{align*}
  Lemma~\ref{lem:weighted-maximum-principle} applied to $\langle Y,\xi\rangle$ gives
  \begin{align*}
    \langle Y,\xi\rangle\leq\max_{\partial E}\langle Y,\xi\rangle
    \quad\text{on }E.
  \end{align*}
  Since this holds for any unit vector $\xi\in\Pi$, we conclude that
  \begin{align}\label{eq:horizontal-bound}
    \sup_E|Y|\leq\max_{\partial E}|Y|<\infty.
  \end{align}

  Next, we derive an upper bound for $f$ on $E$. Let $\{e_1,\ldots,e_n\}$ be a local orthonormal frame on $\Sigma$. Since $\Delta_fY=0$ and $Y=X-\langle X, V\rangle V$, we compute
  \begin{align*}
    \Delta_f|Y|^2
    &=2\sum_{i=1}^n|dY(e_i)|^2\\
    &=2\sum_{i=1}^n|e_i-\langle e_i,V\rangle V|^2\\
    &=2(n-|V^\top|^2)\geq2(n-1)\geq2.
  \end{align*}
  Note that the last inequality uses the assumption $n\geq2$. Define
  \begin{align*}
    \Psi:=f+|Y|^2.
  \end{align*}
  By \eqref{eq:weighted-f} and the above inequality, $\Delta_f\Psi\geq1$. Using \eqref{eq:translator-gradient} and the orthogonality of $Y$ and $V$, we have
  \begin{align*}
    \nabla\Psi=-V^\top+2Y^\top.
  \end{align*}
  It follows from \eqref{eq:horizontal-bound} that
  \begin{align*}
    |\nabla\Psi|
    \leq1+2|Y|
    \leq1+2\max_{\partial E}|Y|.
  \end{align*}
  Thus, $|\nabla\Psi|$ is bounded on $E$, and hence
  \begin{align*}
    \int_E|\nabla\Psi|\,d\mu_f<\infty.
  \end{align*}
  Applying Lemma~\ref{lem:weighted-maximum-principle} again, we obtain
  \begin{align*}
    f\leq\Psi\leq\max_{\partial E}\Psi=:C_E<\infty
    \quad\text{on }E.
  \end{align*}
  Consequently,
  \begin{align*}
    \Vol_f(E)=\int_Ee^{-f}\,d\mu\geq e^{-C_E}\Vol(E),
  \end{align*}
  where $\Vol(E)$ denotes the Riemannian volume of $E$.

  By a result of Cavalcante, Mirandola and Vit\'orio \cite[Theorem B]{CavalcanteMirandolaVitorio15} (see the arXiv version for the case $p=\infty$), every end of a complete noncompact submanifold immersed in Euclidean space with bounded mean curvature has infinite volume. Since $|H|\leq1$ on $\Sigma$, we have $\Vol(E)=\infty$, which, by the preceding inequality, contradicts the assumption that $\Vol_f(E)<\infty$.
\end{proof}

\begin{remark}\label{rem:gap-IR24}
  In the proof of \cite[Proposition 3.4]{ImperaRimoldi24}, Impera and Rimoldi consider an end $E$ with respect to an intrinsic geodesic ball $B_{R_0}^\Sigma(p)$. Setting $E_R:=E\cap B_R^\Sigma(p)$, they obtain
  \begin{align*}
    \frac{d}{dR}\Vol_f(E_R)-\frac{1}{2C}\Vol_f(E_R)
    +\frac{1}{2C}\Vol_f(\partial E)\geq0,
  \end{align*}
  where $C>0$ is a constant independent of $R$ and $\Vol_f(\partial E)$ denotes the $(n-1)$-dimensional weighted volume of $\partial E$. By comparison with the solution of the corresponding ODE with the initial condition $w(R_0)=\Vol_f(E_{R_0})=0$, they obtain
  \begin{align*}
    \Vol_f(E_R)\geq w(R)=Ae^{R/(2C)}+\Vol_f(\partial E)
  \end{align*}
  for some constant $A$. However, the initial condition implies that
  \begin{align*}
    A=-\Vol_f(\partial E)e^{-R_0/(2C)}<0.
  \end{align*}
  Thus, the claimed conclusion $\Vol_f(E)=\infty$ does not follow from this comparison.
\end{remark}

\begin{remark}
  Batista and Mirandola \cite[Theorem 3]{BatistaMirandola15} proved a weighted version of the infinite volume property of ends under the additional assumption that the weight function is bounded from above. Since $f$ is not necessarily bounded from above on a translator, their result cannot be applied directly.
\end{remark}

\begin{remark}
  The dimension assumption $n\geq2$ in Theorem~\ref{thm:infinite-f-volume} is essential. Indeed, consider the translator $X:\R\to\R^2$ given by $X(y)=(0,y)$ with translation vector $V=(0,1)$. In this case, $f(y)=-y$ and $d\mu_f=e^y\,dy$. For the end $E=(-\infty,-1)$ with respect to $\Omega=(-1,1)$, we have
  \begin{align*}
    \Vol_f(E)=\int_{-\infty}^{-1}e^y\,dy=e^{-1}<\infty.
  \end{align*}
\end{remark}

The weighted Poincar\'e inequality \eqref{eq:weighted-poincare} and Theorem~\ref{thm:infinite-f-volume}, together with Proposition~\ref{prop:non-f-parabolicity-criterion}, yield the following corollary.

\begin{corollary}[{cf.~\cite[Remark 3.5]{ImperaRimoldi24}}]\label{cor:non-f-parabolicity}
  Let $X:\Sigma^n\to\R^m$ be a complete translator with $n\geq2$. Then, for any relatively compact domain $\Omega\Subset\Sigma$ with smooth boundary, every end $E\in\Ecal_\Omega(\Sigma)$ is non-$f$-parabolic.
\end{corollary}

Consequently, applying \eqref{eq:weighted-li-tam-end-bound} to $\Sigma$, we obtain
\begin{align}\label{eq:translator-end-bound}
  e(\Sigma)\leq\dim\Hcal^\infty_f(\Sigma).
\end{align}

%------------------------------------------------------------------------------
\subsection{Proof of Theorem~\ref{thm:main2}}\label{subsec:proof-main2}

Let $X:\Sigma^n\to\R^m$ be a complete translator with $n\geq2$ and $\lambda(X)<\infty$. As in Subsection~\ref{subsec:rough-ends}, we consider the ancient translating mean curvature flow $\Mcal=\{F_t\}_{t<0}$ given by
\begin{align*}
  F_t=X\circ\phi_t+tV,
\end{align*}
where $\{\phi_t\}_{t\in\R}$ is the one-parameter group of diffeomorphisms generated by $-V^\top$. Denote by $g$ and $g_t$ the metrics induced by $X$ and $F_t$, respectively. Since $g_t=\phi_t^*g$, the map $\phi_t:(\Sigma,g_t)\to(\Sigma,g)$ is an isometry.

For any $u\in\Hcal^\infty_f(\Sigma)$, define
\begin{align*}
  U(p,t):=u(\phi_t(p)).
\end{align*}
Since $\phi_t$ is generated by $-V^\top$, it follows from \eqref{eq:translator-gradient} that
\begin{align*}
  \partial_t U
  =-\langle\nabla u,V^\top\rangle\circ\phi_t
  =\langle\nabla u,\nabla f\rangle\circ\phi_t.
\end{align*}
On the other hand, since $\phi_t$ is an isometry, we have
\begin{align*}
  \Delta_{g_t}U=(\Delta u)\circ\phi_t.
\end{align*}
Consequently,
\begin{align*}
  (\partial_t-\Delta_{g_t})U=-(\Delta_f u)\circ\phi_t=0.
\end{align*}
The boundedness of $u$ implies that $U\in\Pcal_0(\Mcal)$. Since $\phi_t$ is a diffeomorphism for each $t<0$, the linear map $u\mapsto U$ is injective. Hence, we obtain
\begin{align}\label{eq:caloric-dimension-comparison}
  \dim\Hcal^\infty_f(\Sigma)\leq\dim\Pcal_0(\Mcal).
\end{align}

\begin{proof}[Proof of Theorem~\ref{thm:main2}]
  It suffices to show that Theorem~\ref{thm:main1} is applicable to $\Mcal$. By a result of Chini \cite[Lemma 24]{Chini20}, a complete noncompact oriented submanifold immersed in Euclidean space with bounded mean curvature and finite entropy is properly immersed. The orientability assumption can be removed by passing to the orientable double cover $\pi:\widetilde{\Sigma}\to\Sigma$ if necessary. Indeed, completeness and boundedness of the mean curvature are preserved, and
  \begin{align*}
    \lambda(X\circ\pi)=2\lambda(X)<\infty.
  \end{align*}
  Thus, $X\circ\pi$ is proper, and hence so is $X$. In particular, since $|H|\leq1$ on a translator, every complete translator with finite entropy is properly immersed.

  By Lemma~\ref{lem:translator-properness}, the associated ancient mean curvature flow $\Mcal$ is proper in spacetime. Moreover, since $\lambda(F_t)=\lambda(X)$ for all $t<0$, Theorem~\ref{thm:main1} yields
  \begin{align*}
    \dim\Pcal_0(\Mcal)\leq\lambda(X).
  \end{align*}
  Combining this estimate with \eqref{eq:translator-end-bound} and \eqref{eq:caloric-dimension-comparison}, we conclude that
  \begin{align*}
    e(\Sigma)
    \leq\dim\Hcal^\infty_f(\Sigma)
    \leq\dim\Pcal_0(\Mcal)
    \leq\lambda(X).
  \end{align*}
  This completes the proof of Theorem~\ref{thm:main2}.
\end{proof}

%==============================================================================
\appendix
\section{Isomorphism between \texorpdfstring{$\Hcal^\infty_f(\Sigma)$}{H} and \texorpdfstring{$\Pcal_0(\Mcal)$}{P} on translators}
%==============================================================================

Let $X:\Sigma^n\to\R^m$ be a complete translator with translation vector $V$ and finite entropy $\lambda(X)$. As in Subsection~\ref{subsec:rough-ends}, we set $f=-\langle X,V\rangle$ and let $\{\phi_t\}_{t\in\R}$ be the one-parameter group of diffeomorphisms generated by $-V^\top$. Let $\Mcal=\{F_t\}_{t<0}$ be the associated ancient translating mean curvature flow given by
\begin{align*}
  F_t=X\circ\phi_t+tV.
\end{align*}

In the proof of Theorem~\ref{thm:main2}, we established a linear injection from $\Hcal^\infty_f(\Sigma)$ into $\Pcal_0(\Mcal)$. Although injectivity was sufficient for our purpose, the following stronger result is of independent interest.

\begin{theorem}\label{thm:translator-isomorphism}
  Let $X:\Sigma^n\to\R^m$ be a complete translator with finite entropy, and let $\Mcal$ be the associated ancient translating mean curvature flow.
  Then the correspondence $\Hcal^\infty_f(\Sigma)\ni u\mapsto U\in\Pcal_0(\Mcal)$ defined by $U(p,t)=u(\phi_t(p))$ is a linear isomorphism.
\end{theorem}

\begin{proof}
  It suffices to prove the surjectivity of the correspondence.
  As shown in Subsection~\ref{subsec:proof-main2}, the finite entropy of $X$ implies that $X$ is properly immersed and that $\Mcal$ is proper in spacetime.

  We first derive an energy estimate for bounded ancient caloric functions on $\Mcal$. Fix a spacetime center $(x_0,t_0)\in\R^m\times(-\infty,0)$ and write $\rho=\rho_{x_0,t_0}$. For any $Q\in\Pcal_0(\Mcal)$, using the same cutoff function $\eta_R$ as in the proof of Lemma~\ref{lem:gaussian-monotonicity} and applying Young's inequality so as to retain a gradient term, we obtain
  \begin{align*}
    (\partial_t-\Delta_{g_t})(\eta_R^2Q^2)
    \leq-\eta_R^2|\nabla Q|^2+\frac{C}{R^2}\|Q\|_\infty^2.
  \end{align*}
  It follows from \eqref{eq:weighted-huisken-inequality} and integration over $[t_1,t_2]$ with $t_1<t_2<t_0$ that
  \begin{align*}
    \int_{t_1}^{t_2}\int_\Sigma\eta_R^2|\nabla Q|^2\rho\,d\mu_t\,dt
    &\leq\int_\Sigma(\eta_R^2Q^2\rho)(\cdot,t_1)\,d\mu_{t_1}
    +\frac{C\lambda(X)}{R^2}\|Q\|_\infty^2(t_2-t_1)\\
    &\leq\lambda(X)\|Q\|_\infty^2
    \left(1+\frac{C(t_2-t_1)}{R^2}\right).
  \end{align*}
  Applying Fatou's lemma as $R\to\infty$ and then letting $t_1\to-\infty$, we conclude that
  \begin{align}\label{eq:ancient-energy}
    \int_{-\infty}^{t_2}\int_\Sigma|\nabla Q|^2\rho\,d\mu_t\,dt
    \leq\lambda(X)\|Q\|_\infty^2
  \end{align}
  for any $t_2<t_0$.

  Now let $U\in\Pcal_0(\Mcal)$ and define
  \begin{align*}
    u(q,t):=(U\circ\Phi^{-1})(q,t)=U(\phi_{-t}(q),t),
  \end{align*}
  where $\Phi:\Sigma\times(-\infty, 0)\to \Sigma\times(-\infty,0)$ is the diffeomorphism defined in the proof of Lemma~\ref{lem:translator-properness}.
  Then $u$ is bounded. Recall that $\phi_t:(\Sigma,g_t)\to(\Sigma,g)$ is an isometry and that $\{\phi_t\}_{t\in\R}$ is generated by $\nabla f=-V^\top$.
  Since $U=u\circ\Phi$, by the chain rule, we have
  \begin{align*}
    \partial_tU
    =(\partial_tu+\langle\nabla f,\nabla u\rangle)\circ\Phi.
  \end{align*}
  On the other hand, since $\phi_t$ is an isometry, for each $t<0$ we have
  \begin{align*}
    \Delta_{g_t}U(\cdot,t)
    =\Delta_{g_t}(u(\cdot,t)\circ\phi_t)=(\Delta_gu(\cdot,t))\circ\phi_t=((\Delta_gu)\circ\Phi)(\cdot,t).
  \end{align*}
  Combining these identities, we obtain
  \begin{align*}
    0=(\partial_t-\Delta_{g_t})U
    =((\partial_t-\Delta_f)u)\circ\Phi.
  \end{align*}
  Hence $u$ satisfies the drift heat equation
  \begin{align*}
    (\partial_t-\Delta_f)u=0.
  \end{align*}
  Thus, it remains only to show that $u$ is independent of $t$.

  Fix $h>0$ and define the functions
  $z,w:\Sigma\times(-\infty,0)\to\R$ by
  \begin{align*}
    z(q,t):=\int_{t-h}^t u(q,s)\,ds,\quad
    w(q,t):=u(q,t)-u(q,t-h).
  \end{align*}
  Then $z$ and $w$ are bounded solutions of the drift heat equation
  and satisfy
  \begin{align*}
    \partial_tz=\Delta_fz=w.
  \end{align*}
  By the same computation as above, the functions
  \begin{align*}
    Z:=z\circ\Phi,\quad W:=w\circ\Phi
  \end{align*}
  belong to $\Pcal_0(\Mcal)$.

  For $t<t_0$, setting $\tau:=t_0-t$, we define
  \begin{align*}
    G_t:=(4\pi\tau)^{-n/2}
    e^{-\frac{|X+tV-x_0|^2}{4\tau}}.
  \end{align*}
  For a smooth function $v$ on $\Sigma\times(-\infty,0)$, set
  \begin{align*}
    E_v(t):=\int_\Sigma|\nabla v|^2G_t\,d\mu,
  \end{align*}
  where the gradient and the volume element are taken with respect to $g$. Since $\rho(\cdot,t)=G_t\circ\phi_t$ and $\phi_t$ is an isometry, by a change of variables we have
  \begin{align*}
    \int_\Sigma|\nabla Z|^2\rho\,d\mu_t=E_z(t),\quad
    \int_\Sigma|\nabla W|^2\rho\,d\mu_t=E_w(t).
  \end{align*}
  Fix $t_2<t_0$. Applying \eqref{eq:ancient-energy} to $Z$ and $W$, we obtain
  \begin{align*}
    \int_{-\infty}^{t_2}(E_z(t)+E_w(t))\,dt<\infty.
  \end{align*}
  Consequently, there exists a sequence $t_j\to-\infty$ such that
  \begin{align}\label{eq:vanishing-energy}
    E_z(t_j)+E_w(t_j)\to0.
  \end{align}

  On the other hand, by the definition of $G_t$, we have
  \begin{align*}
    |\nabla\log G_t|
    \leq\frac{|X+tV-x_0|}{2\tau}.
  \end{align*}
  Hence, setting $s:=|X+tV-x_0|/\sqrt{\tau}$ and using the inequality $s^2e^{-s^2/4}\leq Ce^{-s^2/8}$ as in the proof of Lemma~\ref{lem:center-independence}, we obtain
  \begin{align*}
    |\nabla\log G_t|^2G_t
    \leq\frac{C_n}{\tau}(8\pi\tau)^{-n/2}
    e^{-\frac{|X+tV-x_0|^2}{8\tau}}.
  \end{align*}
  By the entropy bound, it follows that
  \begin{align}\label{eq:gaussian-log-gradient}
    \int_\Sigma|\nabla\log G_t|^2G_t\,d\mu
    \leq\frac{C_n\lambda(X)}{\tau}.
  \end{align}

  At each time $t=t_j$, we introduce the cutoff function
  $\chi_R:=\eta(X/R)$ with $\eta$ as in the proof of
  Lemma~\ref{lem:gaussian-monotonicity}.
  Since $X$ is proper as noted above, $\chi_R$ has compact support.
  Multiplying $\Delta_fz=w$ by $\chi_RwG_t$ and integrating by parts,
  we obtain
  \begin{align*}
    \int_\Sigma\chi_Rw^2G_t\,d\mu
    &=-\int_\Sigma\chi_R\langle\nabla w,\nabla z\rangle G_t\,d\mu\\
    &\quad-\int_\Sigma\chi_Rw
    \langle\nabla f+\nabla\log G_t,\nabla z\rangle G_t\,d\mu\\
    &\quad-\int_\Sigma wG_t
    \langle\nabla\chi_R,\nabla z\rangle\,d\mu.
  \end{align*}
  By the Cauchy--Schwarz inequality, the bounds
  $0\leq\chi_R\leq1$, $|\nabla\chi_R|\leq C/R$ and
  $|\nabla f|\leq1$, the entropy bound, and
  \eqref{eq:gaussian-log-gradient}, we have
  \begin{align*}
    \int_\Sigma\chi_Rw^2G_t\,d\mu
    &\leq E_w(t)^{1/2}E_z(t)^{1/2}+\|w\|_\infty\lambda(X)^{1/2}
    \left(1+\frac{C_n}{\sqrt{\tau}}+\frac{C}{R}\right)
    E_z(t)^{1/2}.
  \end{align*}
  Letting $R\to\infty$ and applying the dominated convergence
  theorem, we obtain
  \begin{align*}
    \int_\Sigma w^2G_t\,d\mu
    \leq E_w(t)^{1/2}E_z(t)^{1/2}
    +\|w\|_\infty\lambda(X)^{1/2}
    \left(1+\frac{C_n}{\sqrt{\tau}}\right)E_z(t)^{1/2}.
  \end{align*}
  Combining this with \eqref{eq:vanishing-energy}, we obtain
  \begin{align*}
    \lim_{j\to\infty}\int_\Sigma w(\cdot,t_j)^2G_{t_j}\,d\mu=0.
  \end{align*}
  Recalling that $W(\cdot,t)=w(\cdot,t)\circ\phi_t$, $\rho(\cdot,t)=G_t\circ\phi_t$, and $\phi_t$ is an isometry, by a change of variables and Lemmas~\ref{lem:gaussian-monotonicity} and \ref{lem:center-independence}, we obtain
  \begin{align*}
    I_W(-\infty)
    &=\lim_{j\to\infty}I_W^{x_0,t_0}(t_j)\\
    &=\lim_{j\to\infty}\int_\Sigma W(\cdot,t_j)^2\rho(\cdot,t_j)\,d\mu_{t_j}\\
    &=\lim_{j\to\infty}\int_\Sigma w(\cdot,t_j)^2G_{t_j}\,d\mu=0.
  \end{align*}
  Therefore, Proposition~\ref{prop:sharp-pointwise} implies that
  $W\equiv0$, and hence $w\equiv0$.

  Since $h>0$ was arbitrary, we conclude that $u$ is independent of $t$. Consequently, $\Delta_fu=0$, so that $u\in\Hcal^\infty_f(\Sigma)$. By construction, we have
  \begin{align*}
    U(p,t)=(u\circ\Phi)(p,t)=u(\phi_t(p),t)=u(\phi_t(p)).
  \end{align*}
  This proves the surjectivity of the correspondence and completes the proof.
\end{proof}

%------------------------------------------------------------------------------
\subsection*{AI Disclosure}

The proof strategies and mathematical arguments were developed and refined through an interactive process with ChatGPT. It was also used for editorial assistance in preparing the manuscript. All calculations and arguments were independently checked by the author, who takes full responsibility for the mathematical content of the article.

% References

\end{document}